\documentclass[runningheads,orivec]{llncs}
\usepackage[T1]{fontenc}
\usepackage{newtxtext}
\usepackage[varvw]{newtxmath}
\usepackage{graphicx,booktabs,array}
\usepackage{microtype}
\usepackage[hidelinks]{hyperref}
\usepackage{xcolor}
\usepackage{mathtools}

\begin{document}
\title{Sensitivity of Electric Bus Fleet Schedules to Spatial and Temporal Charging Prices}
\titlerunning{Electric Bus Schedule Sensitivity to Charging Prices}
\author{Nathan Cho\textsuperscript{*} \and Andrea Lodi \and Anna Scaglione}
\authorrunning{N. Cho et al.}
\institute{Cornell Tech, New York, NY, USA\\
\textsuperscript{*}Corresponding author\quad \email{nc437@cornell.edu}}
\maketitle

\begin{abstract}
Electricity prices that vary across stations and time give transit operators an incentive to adjust electric bus schedules. Under a fixed timetable, battery limits and shared station plug capacities, we measure the additional savings from reassigning passenger trips between buses once charging has already been optimized. We study 34 overlapping five-bus cases drawn from weekday schedules for one of Transdev Sverige's electric bus operations. We generate candidate trip assignments by column generation with a diving heuristic and solve a mixed-integer linear program to optimize charging times, locations and energy purchases for each assignment. In our main experiment, we double the price at each station during the five-minute intervals in which Transdev Sverige scheduled charging there. Reassigning trips lowers the daytime electricity cost in 23 of 34 cases. Deadhead distance increases in 21 of these cases and decreases in two. Across all 34 cases, reassignment yields a median cost saving of 6.44\% and a median deadhead increase of 9.55\%, relative to retaining the flat-price assignment under the same surcharge.

\keywords{Mixed integer programming \and Column generation \and Electric vehicle scheduling \and Public transport}
\end{abstract}

\section{Introduction}
The introduction of electric buses into transit fleets has led to a number of new optimization problems related to scheduling, particularly in the presence of recharging constraints. In this paper, we consider an area that remains relatively unexplored, namely the sensitivity of electric bus schedules to charging prices.

This sensitivity arises in part because the trips assigned to a bus determine when and where it can charge. When charging during a layover becomes expensive, a dispatcher can delay the charge or use another station. Suppose a bus can reach a cheaper charger but cannot return in time for its next trip. If another bus covers that trip instead, the first bus gains time to charge, though the second bus may have to travel farther or charge at a costlier station. The passenger timetable stays fixed, but the total distance traveled without passengers (deadhead distance) may change.

This tradeoff raises two questions. How large a price increase is needed before changing trip assignments pays off? Once it does, how much can the operator save beyond reoptimizing charging alone, and how does total deadhead distance change?

\paragraph{Related Work.}
Perumal et al.~\cite{perumal2022electric} distinguish vehicle scheduling from charge scheduling in their review of electric bus planning. The distinction matters when prices vary over the day. For a bus with prescribed trips, Liu et al.~\cite{liu2022tod} study how the price difference between peak and off-peak periods affects charging. When the operator also assigns trips, the layovers available for charging become decisions. Van Kooten Niekerk et al.~\cite{van2017scheduling} incorporate time-varying electricity prices into vehicle scheduling. Zhang et al.~\cite{zhang2024tou} jointly schedule trips and partial charges under time-of-use prices with limited chargers.

Shared chargers link the decisions of different buses. De Vos et al.~\cite{devos2024capacity} use column generation and diving to schedule electric vehicles with capacitated charging stations. Wu et al.~\cite{WU2022322} consider operating cost and peak charging load under time-of-use surcharges. Duan et al.~\cite{duan2023flexible} allow the operator to shift departure times as well as adjust charging. Nath et al.~\cite{nath2024cooptimization} compare integrated and sequential decisions about station locations, trip assignments and charging.

Dab\v{c}evi\'{c} et al.~\cite{dabcevic2026ga,dabcevic2026milp} study the tradeoff among fleet size, deadhead distance and charging cost under station-specific hourly prices. We ask how the chosen assignment and the distance traveled change as the price difference itself grows.

We hold the fleet, timetable and charging infrastructure fixed. We raise the price at a specified set of locations and times in steps. At each price, we compare two policies, both of which can change charging locations, times and amounts.
Only one policy can change which bus serves each trip, and thus we separate the savings from reassigning trip schedules from those available through changing charging decisions alone.

\paragraph{Contributions.}
We analyze 34 overlapping five-bus cases drawn from weekday schedules at Transdev Sverige. Using a column generation framework, we compare fixed-assignment and reassignment policies at identical prices so that the cost difference isolates the value of trip reassignment beyond charging flexibility alone. This study makes three contributions.

First, we quantify price sensitivity across charging cost premiums from +2\% to +200\% and in the high-surcharge limit. Eight cases change assignment by +10\%, 17 by +25\% and 24 by +200\%. When the price doubles in Transdev Sverige's five-minute charging blocks, reassignment lowers the cost in 23 of 34 cases, with a median saving of 6.44\% across all 34 cases relative to keeping the flat-price assignment. Even as the surcharge grows arbitrarily large, only eight of the 34 assignment pools allow buses to avoid all charging at the surcharged locations and times.

Second, we test whether the response depends on where and when prices rise. At +100\% across all 34 cases, extending the surcharge from five-minute blocks to full hours raises the median saving to 8.05\% and increases the number of cases with savings from 23 to 26.
Across these cases, we compare the surcharge on Transdev Sverige's station-hours with an all-day surcharge at a single station and with three separate five-hour surcharges applied at all sites.
The station-hour surcharge produces the largest median fixed-assignment cost increase and prompts the most reassignment. Under the other four tariffs, fewer than half of the cases change assignment and the median saving rounds to zero, although individual cases still save even when all sites are surcharged simultaneously.

Third, we measure the deadhead response and its cost tradeoff. Median deadhead elasticity peaks at +30\% and remains lower at all higher premiums tested. At +100\%, reassignment changes deadhead distance by a median +9.55\% across all 34 cases, increasing it in 21 of the 23 cases with savings and reducing it in two. Adding an illustrative USD 0.50 per deadhead kilometer for non-energy costs leaves 14 of the 34 cases with a net saving.

The remainder of the paper is organized as follows. 
Section~\ref{design} presents the model and methods. 
Section~\ref{cases} describes the experimental design. 
Section~\ref{results} reports the results and 
Sect.~\ref{scope} concludes.

\section{Model and Methods}\label{design}
\subsection{Schedules and Electricity Charging Prices}
An \emph{assignment} specifies which passenger trips each bus serves and in what order. Each trip in the timetable $T$ must be served once at its scheduled time. A \emph{schedule} $x$ also specifies deadheading, charging stops and battery states for all five buses.

\begin{figure}[htbp]
\centering
\includegraphics[width=.98\linewidth]{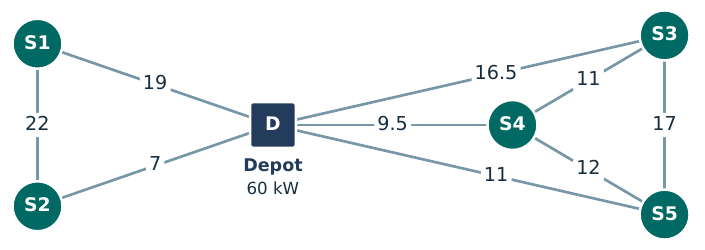}
\Description{Deadhead times from depot D to stations S1 through S5 are 19, 7, 16.5, 9.5 and 11 minutes, respectively. The link between S1 and S2 takes 22 minutes. Travel between S3 and S4 takes 11 minutes, between S3 and S5 takes 17 minutes and between S4 and S5 takes 12 minutes.}
\caption{Recorded deadhead times in minutes between charging
sites. The model rounds times up to whole minutes.
The depot (D) has unlimited plugs. S3 has two plugs and each
other station has one.}
\label{fig:network}
\end{figure}

Let $J$ be the charging sites, including $\mathrm{Depot}$ (D in Fig.~\ref{fig:network}). We divide the 26-hour horizon from midnight to 02:00 the next day into minutes $\tau\in\mathcal M=\{0,\ldots,1559\}$, where minute $\tau$ is $[\tau,\tau+1)$. The set $S\subseteq J\times\mathcal M$ marks the site--minute pairs subject to the premium. For each case, we use the recorded charging stops of its five duties. Under session and hourly pricing, we mark every minute of each pricing block that overlaps a stop at that site. A stop from 10:05 to 10:14 marks two five-minute blocks (10:05--10:15) under \emph{session pricing} and the full 10:00--11:00 hour under \emph{hourly pricing}. Under hourly pricing, the last price block covers 00:00--02:00 on the second day. We keep $S$ fixed across schedules.

Let $p_0>0$ be the flat price and $\delta\geq0$ the premium in USD/kWh. If schedule $x$ buys $e_{s\tau}(x)$ kWh at charging site $s$ in minute $\tau$, the unit price and the daytime cost for that schedule are
\begin{alignat}{2}
 p_{s\tau}(\delta)&=p_0+\delta w_{s\tau} &&\qquad (s,\tau)\in J\times\mathcal M, \label{eq:price}\\
 C_\delta(x)&=\sum_{s\in J}\sum_{\tau\in\mathcal M}p_{s\tau}(\delta)\,e_{s\tau}(x). && \label{eq:bill}
\end{alignat}
Here $w_{s\tau}=1$ on $S$ and zero elsewhere. For example, at $\delta=p_0$ the charging price doubles on $S$. We bill each part of a charge at the price in effect when the energy is delivered.

\paragraph{Choice of Surcharged Intervals.}
In principle, a surcharge could apply to any subset of charging locations and times. Basing $S$ on Transdev Sverige's recorded plan fixes the surcharge before optimization so both policies face the same prices at every premium level. Our flat-price optimization determines the baseline assignment that the operator can subsequently retain or change.

Transdev Sverige scheduled the five duties as part of a larger operation. When we reoptimize only the trips covered by those duties, charging locations and times may change even under flat prices. The overlap between our optimized schedules and $S$ therefore varies across cases.

Several charging plans can have the same flat-price cost. Defining $S$ from one such plan would make the surcharge depend on how the solver breaks ties. Our experiment measures the response to surcharges on recorded charging patterns. We do not sample shocks at random or seek a worst-case surcharge. Section~\ref{results} also tests surcharges at one station and across all sites during three five-hour windows.

\subsection{Response Measures}\label{effects}
We evaluate price responses in two stages. First, we run the column-generation and diving search (Sects.~\ref{search}--\ref{pricing}) across multiple price levels to generate feasible five-bus schedules. From each schedule we keep only its assignment (which trips each bus serves and in what order) and remove duplicates that differ only by bus labels. Together with Transdev Sverige's assignment, these distinct assignments form the candidate \emph{pool} for each case. Second, at every test price $\delta$, we solve one mixed-integer linear program (MILP; Sect.~\ref{cases}) per assignment in the pool to minimize~\eqref{eq:bill} jointly for all five buses, optimizing charging locations, times and amounts from scratch while keeping each bus's trip sequence fixed.

\smallskip\noindent\textbf{Flat price, $x_0$.} At $\delta=0$, we optimize charging for each assignment in the pool and select a baseline schedule (Sect.~\ref{cases}). Its assignment may differ from Transdev Sverige's original schedule.

\smallskip\noindent\textbf{Assignment fixed, $\hat x_\delta$.} Keeping the trips of each bus in $x_0$ in order, we optimize charging at premium $\delta$. A bus may detour to a cheaper station. The resulting cost is $\hat C_\delta=C_\delta(\hat x_\delta)$.

\smallskip\noindent\textbf{Reassignment allowed, $x_\delta$.} We compare the optimized costs of all assignments. Their minimum $C^*_\delta$ cannot exceed $\hat C_\delta$ because the baseline assignment remains available. The selected schedule $x_\delta$ keeps the assignment selected at the preceding price level if its reoptimized cost is within tolerance of the minimum. Thus $C_\delta(x_\delta)$ may slightly exceed $C^*_\delta$.

\paragraph{Response to Price.}
Let $D(x)$ be total fleet deadhead distance in kilometers. Relative to flat prices, the change in distance, its sensitivity and its elasticity are
\begin{align}
 \Delta D(\delta)&=D(x_\delta)-D(x_0), \label{eq:distance}\\
 S_D(\delta)&=\frac{\Delta D(\delta)}{\delta}, \label{eq:sensitivity}\\
 E_D(\delta)&=\frac{\Delta D(\delta)/D(x_0)}{\delta/p_0}=\frac{p_0}{D(x_0)}\,S_D(\delta). \label{eq:elasticity}
\end{align}
For $\delta>0$, $S_D$ measures extra kilometers per USD/kWh of premium. If $D(x_0)>0$, $E_D$ divides the percentage change in distance by the percentage price increase on $S$.

\paragraph{Value of Reassignment.}
The percentage cost saving and the percentage change in deadhead distance relative to the fixed assignment at the same premium levels are
\begin{align}
 G_C(\delta) &=100\,\frac{\hat C_\delta-C^*_\delta}{\hat C_\delta}, \label{eq:saving}\\
 G_D(\delta) &=100\,\frac{D(x_\delta)-D(\hat x_\delta)}{D(\hat x_\delta)}. \label{eq:extra}
\end{align}
In all cases, $\hat C_\delta>0$ and $D(\hat x_\delta)>0$. We use the minimum for savings and the selected schedules for distance to avoid reporting route changes for negligible savings. We take medians of case-level ratios.

\paragraph{Charging at Surcharged Locations and Times.}
Let $Q(x)=\sum_{(s,\tau)\in S} e_{s\tau}(x)$ be the energy bought at the locations and times in $S$. We call these \emph{surcharged kWh} even when evaluating a flat-price schedule. Equally cheap schedules at flat prices can differ in $Q(x)$. For both $\hat x_\delta$ and $x_\delta$, we measure the percentage reduction relative to the fixed assignment at the smallest positive premium level tested (+2\%). With $Q_{\mathrm{ref}}=Q(\hat x_{0.02p_0})$, we define
\begin{equation}
 A(x)=100\left(1-\frac{Q(x)}{Q_{\mathrm{ref}}}\right).
 \label{eq:avoidance}
\end{equation}
All 34 cases have $Q_{\mathrm{ref}}>0$.

\subsection{Finding Candidate Routes by Column Generation}\label{search}
Because enumerating the exponential number of feasible combinations of passenger trips and charging stops is intractable, we generate candidate routes using column generation, following standard route-based formulations for electric bus scheduling~\cite{devos2024capacity,zhang2024tou}.
Each column represents one depot-to-depot bus route, including its charging plan.
Column generation alternates between solving a restricted master linear program (LP) over a current route set $\mathcal R'$ and calling a pricing subproblem to add improving routes, stopping when none remain on the search grid or the time limit is reached.

We initialize $\mathcal R'$ from the five passenger trip sequences in Transdev Sverige's original schedule. For each sequence, a dynamic program chooses a least-cost charging plan on the search grid, and each feasible route becomes an initial column. Subsequent iterations can replace any initial route, including by routes combining trips from different buses.

In our setting, the five stations $J_C=J\setminus\{\mathrm{Depot}\}$ have plug limits. We check them in each minute $\tau\in\mathcal M$.

Each available route $r\in\mathcal R'$ has weight $\lambda_r$ and electricity cost $c_r$ under the search surcharge. Binary indicators $a_i^r$ and $b^r_{s\tau}$ record service of trip $i$ and use of one of the $m_s$ plugs at $s$ in minute $\tau$. With bus penalty $B=10^5$ and search cap $\bar K=7$, the restricted master LP, omitting artificial variables, is
\begin{alignat}{3}
 \min_{\lambda}\quad &\mathrlap{\sum_{r\in\mathcal R'}(B+c_r)\lambda_r}
     &&&& \label{eq:master}\\
 \text{s.t.}\quad &\sum_{r\in\mathcal R'}a_i^r\lambda_r &&{}\geq 1
     &\qquad\qquad &i\in T, \label{eq:cover}\\
 &\sum_{r\in\mathcal R'}b^r_{s\tau}\lambda_r &&{}\leq m_s
     &&(s,\tau)\in J_C\times\mathcal M, \label{eq:plugs}\\
 &\sum_{r\in\mathcal R'}\lambda_r &&{}\leq \bar K, && \label{eq:fleet}\\
 &\lambda_r &&{}\geq 0 &&r\in\mathcal R'. \label{eq:domain}
\end{alignat}

Objective~\eqref{eq:master} penalizes fleet size during search and includes electricity costs. Constraint \eqref{eq:cover} covers each trip at least once. Constraint~\eqref{eq:plugs} limits simultaneous charging in each minute, including partial minutes. We add any violated plug constraints~\eqref{eq:plugs} and re-solve the master LP before pricing. Constraint~\eqref{eq:fleet} caps fleet size. Condition~\eqref{eq:domain} allows fractional weights in the LP relaxation. Penalized variables cover trips that the initial routes miss or cannot jointly serve. These artificial variables must be zero to certify LP convergence.

\subsection{Pricing, Diving and Integer Route Selection}
\label{pricing}
Let $\pi_i\geq0$, $\mu_{s\tau}\leq0$ and $\nu\leq0$ be the dual variables of~\eqref{eq:cover}--\eqref{eq:fleet}, respectively. An omitted plug constraint has dual zero. The reduced cost of route $r$ is
\begin{equation}
 \bar c_r=B+c_r-\sum_{i\in T}\pi_i a_i^r
             -\sum_{(s,\tau)\in J_C\times\mathcal M}\mu_{s\tau}b^r_{s\tau}-\nu .
 \label{eq:reduced}
\end{equation}
A dynamic program seeks routes with negative reduced cost, choosing trips and charging jointly. The depot is the source and sink. State $(i,q)$ records battery energy $q$ before trip $i$. After service, the bus travels directly to a later trip or visits a station en route. We round energy down on a 2.5\,kWh grid and test target energy levels every 7.5\,kWh up to full capacity. Candidate charging times include window endpoints and boundaries of price intervals and active plug constraints~\cite{devos2024capacity}.

\paragraph{Diving.}
We temporarily fix the compatible route with the largest fractional weight to one, then other compatible routes with weights of at least 0.7~\cite{sadykov2019diving}. Fixed routes must jointly respect fleet and plug limits. We rerun column generation with these choices, blocking fully occupied station minutes. During a dive, once the artificial variables are zero, pricing stops early if the restricted master objective improves by less than 0.01\% over 30 iterations. We repeat while fractional routes can be fixed and time remains.

\paragraph{Integer Selection.}
We release the fixings, keep the new columns and replace~\eqref{eq:domain} by $\lambda_r\in\{0,1\}$. The resulting binary program can start from a feasible dive solution. It minimizes fleet size, then charging cost at the best fleet size found, using only generated routes.

\section{Experimental Design}\label{cases}
A \emph{case} consists of the 70--168 passenger trips served by five buses. We keep these trips and their times fixed across prices. To construct 28 cases, we order 37 duties from the same operating day once by duty number and three times at random. Each ordering yields seven disjoint groups of five duties, with two duties left over. We add six cases from earlier experiments, giving $4\times7+6=34$ cases. These earlier cases also draw on weekday duty variants. The same trip can appear in more than one case.

We include Transdev Sverige's original trip assignment in every candidate pool, so we can evaluate session and hourly pricing in all 34 cases. Tables~\ref{tab:session} and~\ref{tab:elasticity} report session pricing for this full sample.

We assume $p_0=0.0992$ USD/kWh, the mean of 25 hourly prices in a reference scenario. Across the 34 cases, 686 of 895 distinct trip IDs correspond to trips that start or end at a hub without a charger. Table~\ref{tab:input} lists the operating assumptions.

\begin{table}[htbp]
\caption{Operating assumptions. Only the five modeled buses compete for plugs.}\label{tab:input}
\centering\small
\begin{tabular}{@{}l@{\hspace{1.6em}}p{.65\linewidth}@{}}
\toprule
Battery &240\,kWh initially full, 36\,kWh reserve through return.\\
Non-depot stations&280\,kW. Four single-plug sites and one two-plug site.\\
Depot&60\,kW, unlimited plugs. No overnight refill priced.\\
Deadheading&2\,kWh/km. Direct trip connections allow at most 57 minutes including travel. Station visits may take longer.\\
\bottomrule
\end{tabular}
\end{table}

\paragraph{Generating Assignments.}
We run 11 searches per case under hourly pricing at premiums of 0, 5, 10, 15, 20, 25, 35, 50, 75, 100 and 200\%. Each search allows up to 180 minutes for column generation, 90 for diving including further column generation and 30 for integer route selection. Of $34\times11=374$ searches, 370 had finished when we formed the main pools. Of these, 325 yielded usable five-bus covers and 201 certified that no negative reduced cost route remained on the search grid at the end of initial LP pricing.

If a five-bus cover serves up to four trips more than once, we test every way of assigning each repeated trip to one of the buses covering it. For more than four repeated trips, we test two variants. In the order the routes are listed, we keep each repeated trip on the first bus covering it in one variant and on the last in the other. We keep distinct five-bus assignments with exact coverage, ignoring bus labels.

\paragraph{Charging Optimization.}
We discard the charging decisions in the search columns and minimize~\eqref{eq:bill} jointly for all five buses under shared plug limits~\eqref{eq:capacity}.

For each gap $g\in G$ between trips, before the first trip or after the last trip, binary $y_a$ selects a direct or via-station connection $a\in P_g$. Each connection belongs to one gap, so the sets $P_g$ are disjoint. For a connection with a charging option, let $s(a)\in J$ be the site visited. Charging cells split at minute boundaries at $s\in J_C$ and at clock hours and changes in $w_{s\tau}$ at the depot. Index each cell by its first minute $\tau$. For available pairs $(a,\tau)\in W$, binary $z_{a\tau}$ reserves a cell of capacity $U_{a\tau}$ delivering $u_{a\tau}$. Let $V_{s\tau}=\{a:(a,\tau)\in W,\ s(a)=s\}$ for visits to $s$. Then
\begin{alignat}{3}
 &\sum_{a\in P_g}y_a &&{}=1 &&\qquad g\in G, \label{eq:connection}\\
 &z_{a\tau} &&{}\leq y_a &&\qquad (a,\tau)\in W, \label{eq:reserve}\\
 &0\leq u_{a\tau} &&{}\leq U_{a\tau}z_{a\tau} &&\qquad (a,\tau)\in W, \label{eq:energy}\\
 &\sum_{a\in V_{s\tau}}z_{a\tau} &&{}\leq m_s &&\qquad (s,\tau)\in J_C\times\mathcal M. \label{eq:capacity}
\end{alignat}
In~\eqref{eq:bill}, $e_{s\tau}(x)$ counts energy delivered at $s$ during minute $\tau$, including partial minutes. Since the price is constant within each cell, its contribution is $p_{s(a)\tau}(\delta)\,u_{a\tau}$ even when a depot cell spans several minutes. Each visit allows one continuous charge. All interior cells of an active charging stop charge at full power ($u_{a\tau}=U_{a\tau}$). Battery bounds hold after each trip, deadhead trip and charge. The relative MILP gap target $10^{-6}$ applies only to charging on a given assignment.

\paragraph{Price Evaluation.}
For session pricing, we reuse the 738 assignments from the 34 pools. We evaluate each assignment at the 11 search levels and four additional premiums (+2\%, +30\%, +40\% and +150\%), giving $738\times15=11{,}070$ charging MILP solves. We treat two costs as tied if $|C_1-C_2|\le10^{-4}(C_1+C_2)$. Among assignments tied at the flat minimum we select the cheapest at +2\%. At each higher premium, we switch assignments only if the minimum cost in the pool improves on the reoptimized cost of the preceding assignment by more than this tolerance. Remaining ties within USD $10^{-6}$ favor Transdev Sverige's assignment, lower search premiums, then a fixed identifier.

\section{Results}\label{results}

\subsection{Response to Session Pricing}\label{sec:session}
\begin{figure}[!tp]\centering
\includegraphics[width=.98\linewidth]{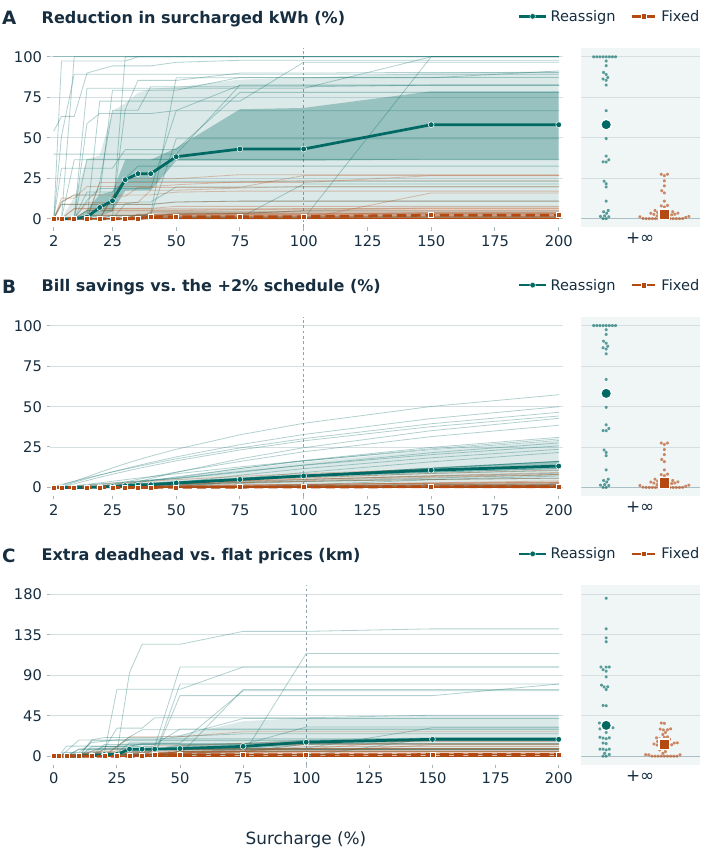}
\Description{At double price, median reductions in surcharged energy are 1.3 percent with the assignment fixed and 43.0 percent with reassignment. Median savings against the repriced reference schedule are 0.25 and 7.11 percent. Median extra deadhead distances relative to flat prices are 1.60 and 15.55 km.}
\caption{Session pricing across 34 cases. A. Reduction in surcharged kWh relative to the fixed-assignment schedule at +2\%. B. Cost savings relative to that same schedule, held unchanged and repriced at each premium. C. Extra deadhead distance relative to flat prices. Thick lines show medians and thin lines show individual cases. Light and dark bands span the 25th--75th and 45th--55th percentiles. The dotted line marks +100\%. At $+\infty$, small dots show individual cases and large symbols show medians.}
\label{fig:response}
\end{figure}

With the assignment fixed, the +2\% schedules buy a median 37.0\% fewer surcharged kWh than the flat-price schedules. In all 34 cases the two schedules have the same deadhead distance and their costs at flat prices agree within USD $10^{-5}$. This first shift reflects a choice among schedules tied at flat prices. Figure~\ref{fig:response}A measures further reductions from the fixed assignment at +2\%. At this premium, three cases already switch assignments.

At +100\%, the median reduction in surcharged kWh reaches 1.3\% with the assignment fixed and 43.0\% with reassignment allowed. The median of the 34 within-case differences is 43.0 percentage points. Relative to the unchanged +2\% schedule repriced at +100\%, the two policies save a median 0.25\% and 7.11\%, respectively (Fig.~\ref{fig:response}B). Relative to flat prices, the median cost increase falls from 38.69\% to 20.79\%, while median extra deadhead distance rises from 1.60 to 15.55\,km (Fig.~\ref{fig:response}C).

Comparing the two policies directly within each case at +100\% gives a median cost saving of 6.44\% and a median deadhead increase of 9.6\,km (Table~\ref{tab:session}). The mean increase is 27.6\,km. All 34 selected schedules attain the pool minima at this premium and all 23 positive savings exceed tolerance.

\begin{table}[htbp]\centering
\caption{Session pricing at +100\% across all 34 cases. Cost savings and deadhead changes are medians relative to the fixed assignment at the same price.}\label{tab:session}
\small\setlength{\tabcolsep}{9pt}
\begin{tabular}{@{}rrrrc@{}}\toprule
\multicolumn{2}{c}{Cost saved} & \multicolumn{2}{c}{Deadhead change} & Cases switching \\
\cmidrule(lr){1-2}\cmidrule(lr){3-4}
6.44\% & USD 14.11 & +9.55\% & +9.6\,km & 23/34 \\
\bottomrule\end{tabular}
\end{table}

Reassignment increases deadhead distance in 21 of the 23 cases with savings. In the other two, it reduces deadheading by 14.5 and 1.9\,km. In the first of these two cases, reassignment cuts the extra deadhead distance relative to flat prices from 16.4 to 1.9\,km and avoids 427.1\,kWh at surcharged locations and times.

Of the 11 cases that keep the fixed assignment, four have alternatives that offer no savings at +100\%. In the remaining seven, the search found only one feasible five-bus assignment. We include these cases with zero observed savings because they are part of the original sample. Better assignments may still exist.

Eight cases switch by +10\%, 17 by +25\% and 24 by +200\%. From +150\% to +200\%, the median reduction in surcharged kWh stays at 58.0\% with reassignment, but median cost savings rise from 9.29\% to 12.13\% as each shifted kWh avoids a larger premium.

Nine of the 34 cases (four of the six earlier cases and five of the constructed cases) had been selected for an earlier study because a new assignment improved on existing plans under hourly pricing. Excluding those nine, reassignment saves money in 16 of 25 cases at +100\% under session pricing, with a median saving of 6.65\%. In a separate check, the four searches completed after the cutoff add five assignments to the original 738. With these additions, the same 23 of 34 cases save money at +100\% and the median saving rises from 6.44\% to 6.62\%. The figures and tables exclude the five late assignments.

\paragraph{Limit as the Surcharge Grows.}
The cost equals $C_0(x)+\delta Q(x)$. We minimize $Q$ on the baseline assignment and across the pool, obtaining $\hat Q$ and $Q^*$, respectively, without the finite-price switching tolerance. The reference cost in Fig.~\ref{fig:response}B is $C_\delta(\hat x_{0.02p_0})$. Its coefficient of $\delta$ is $Q_{\mathrm{ref}}>0$. Thus the limiting percentages in panels A and B coincide for each policy. They are $100(1-\hat Q/Q_{\mathrm{ref}})$ with the assignment fixed and $100(1-Q^*/Q_{\mathrm{ref}})$ with reassignment. For panel C, we break ties in $Q$ by minimizing the flat-price cost. The direct saving~\eqref{eq:saving} tends to $100(1-Q^*/\hat Q)$ since $\hat Q>0$ in all cases.

Four cases avoid charging at all surcharged locations and times at +100\%, six at +200\% and eight at the limit (up to $10^{-5}$\,kWh counts as zero). An additional targeted search that forbids charging on $S$ finds a five-bus solution for one more case despite a pool minimum of 32.68\,kWh. Whether the remaining 25 cases can avoid the surcharge remains unresolved.

\subsection{Spatial and Temporal Price Variation}
Across all 34 cases, extending the surcharge to each full hour touched by a Transdev Sverige charging stop raises median savings at +100\% from 6.44\% to 8.05\%. The same 23 cases switch assignments, plus three more. At +15\%, one charging stop in the hourly solution was too short to deliver the energy specified by the MILP. We therefore exclude that assignment from the hourly comparison, leaving 737 assignments.

The spatial surcharge doubles the price all day at the non-depot station supplying the most energy in each Transdev Sverige schedule. Each temporal surcharge doubles the price at every site, including the depot, for one five-hour window. All use the fleet, charging rates and plug limits in Table~\ref{tab:input}. These are hypothetical surcharges.

Table~\ref{tab:where} compares all five surcharges across all 34 cases. In the six cases whose flat-price search produced no five-bus assignment, 14 of the 24 case-tariff pools under the four additional surcharges contain only Transdev Sverige's assignment, so no reassignment is possible there.

\begin{table}[htbp]\centering
\caption{Hypothetical surcharges at +100\% across all 34 cases. \emph{Increase} is the median fixed-assignment bill increase over flat prices. \emph{Saving} is the median bill saving from reassignment at the same price. \emph{Switching} counts cases that change assignment.}\label{tab:where}
\small\setlength{\tabcolsep}{7pt}
\begin{tabular}{@{}lrrc@{}}\toprule
Surcharged intervals & Increase (\%) & Saving (\%) & Switching \\\midrule
Transdev Sverige station-hours & 57.5 & 8.05 & 26/34 \\
One station all day & 12.8 & 0.00 & 14/34 \\
All sites, 06:00--11:00 & 4.7 & 0.00 & 14/34 \\
All sites, 10:00--15:00 & 9.3 & 0.00 & 13/34 \\
All sites, 16:00--21:00 & 3.3 & 0.00 & 11/34 \\
\bottomrule\end{tabular}
\end{table}

The single station and the morning window prompt the same number of switches (14 each), even though the median fixed-assignment bill increase is 12.8\% for the station versus 4.7\% for the morning window (Table~\ref{tab:where}).
Under each of the four alternatives to station-hour pricing, fewer than half the cases switch and the median saving rounds to 0.00\%.

Under the midday surcharge, moving to another station at the same time cannot avoid the premium. In one case with 97 trips, reassignment reduces charging between 10:00 and 15:00 by 56.5\,kWh relative to the fixed assignment, at the cost of 1.6\,km of extra driving. The cost falls from USD 157.94 to 152.66 (3.35\%) relative to the fixed assignment at the same premium of +100\%.

\paragraph{Effect of the Candidate Assignments.}
Session and hourly pricing use the pools generated under hourly pricing; hourly pricing omits the one assignment excluded above. Each of the four other tariffs has its own pool. We generate assignments at ten positive premiums for station-hours and five for each other tariff (10, 25, 50, 100 and 200\%). The choice of search premiums can affect the comparison. In one case, the assignment found at +5\% had the lowest cost both at flat prices and at +100\%. Restricting the station-hour search to the five premiums used for the other tariffs removed this assignment and changed the baseline.

Failure to find a cheaper assignment in a given pool therefore gives no guarantee that none exists outside it.

\subsection{One Timetable Under Session Pricing}
\begin{figure}[!t]\centering\includegraphics[width=.98\linewidth]{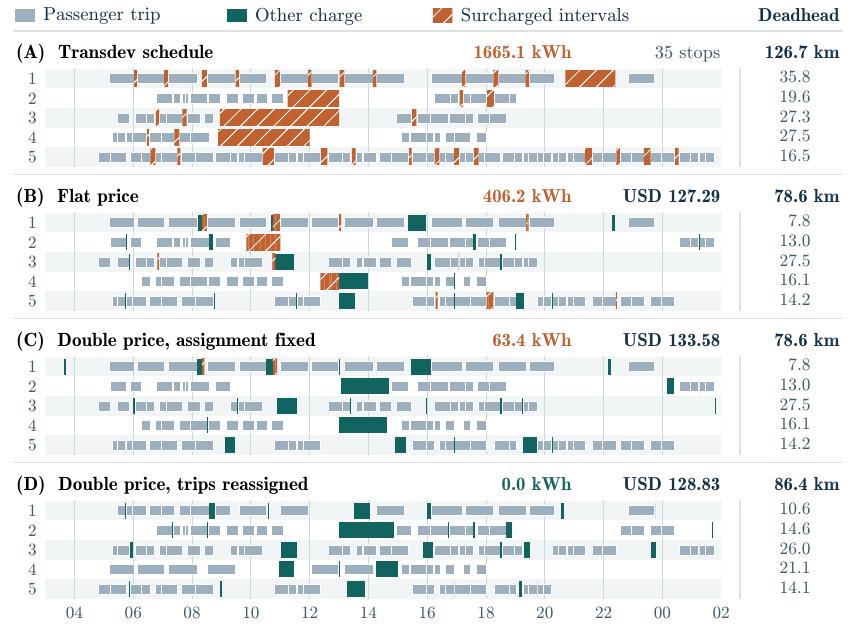}
\Description{Four timelines cover the same 109 trips. The fixed assignment retains 63.4 kWh of charging in the surcharged intervals at double price. Reassignment avoids these intervals and adds 7.8 km of deadheading.}
\caption{Session pricing from 03:00 to 02:00 the next day. Stripes and kWh totals show charging at surcharged locations and times. The right column shows deadhead km per bus and fleet totals in bold, including depot legs. We reconstruct A from recorded routes. B and C keep the same trips per bus. We align rows in A and D with B by trip overlap.}\label{fig:day}
\end{figure}

All four schedules in Fig.~\ref{fig:day} serve the same 109 passenger trips exactly once. Transdev Sverige's 35 charging stops mark 151 blocks. Ten stops would require higher charging rates than we assume, so we give modeled costs only for B--D.

With B's assignment, the flat-price schedule buys 406.2\,kWh at surcharged locations and times and the +2\% schedule buys 63.4\,kWh. The two schedules cost the same at flat prices. At +100\% (C), the same 63.4\,kWh remain. Both B and C require 78.6\,km of deadheading.

The first observed switch occurs at +30\%. At +25\% the saving of USD 0.0253 falls just short of the USD 0.0258 tolerance. At +100\%, reassignment (D) raises deadheading to 86.4\,km (+7.8\,km). Avoiding the surcharge entirely saves 3.55\% over C despite buying 15.6 more kWh.

\subsection{Deadhead Distance and the Value of Reassignment}
At +100\%, $\delta=p_0$ and $E_D=\Delta D/D(x_0)$.
The median increase of 13.5\% over flat prices includes detours to cheaper stations even when trips stay fixed. Table~\ref{tab:session} isolates the additional change from reassignment at the same price (9.55\%).

\begin{table}[htbp]\centering
\caption{Session pricing relative to flat prices. Medians across 34 cases. Sensitivity $S_D$ is in km per USD/kWh. Elasticity $E_D$ is dimensionless.}\label{tab:elasticity}
\small\setlength{\tabcolsep}{6pt}\begin{tabular}{@{}lrrrrrrr@{}}
\toprule
Premium &10\%&25\%&30\%&50\%&75\%&100\%&200\%\\
\midrule
$\Delta D$ (km)&0.00&1.95&7.80&8.45&10.90&15.55&18.71\\
$S_D$&0.0&78.6&262.1&170.4&146.5&156.8&94.3\\
$E_D$&0.000&0.079&0.251&0.195&0.133&0.135&0.082\\
\bottomrule\end{tabular}
\end{table}
Median elasticity peaks at +30\% surcharge (Table~\ref{tab:elasticity}).
Doubling the surcharge from +100\% to +200\% adds only 3.16\,km to the median distance change; 23 of the 24 cases that switch by +200\% have already switched at +100\%.

Charging cost for deadheading is already included in the objective function.
If extra driving also incurs an illustrative USD 0.50/km for maintenance and tire wear (holding schedules fixed and excluding driver time and overnight charging), 14 of the 34 cases still achieve net savings above tolerance at +100\% surcharge.

\section{Conclusion}\label{scope}
We have considered the sensitivity of route schedules to changes in recharging prices, a research question that is still not fully explored. We tested some natural configurations on data from Transdev Sverige, a large European bus operator.

Doubling the price in Transdev Sverige's five-minute charging blocks prompted reassignment in 23 of 34 cases. Median savings were 6.44\% under session pricing and 8.05\% when the surcharge covered entire hours. A bus can sometimes avoid a five-minute surcharge by moving a charge within the same layover. Reassignment gives the operator another option when the cheaper interval lies outside that layover.

The electricity cost alone can overstate the operating benefit. In 21 of the 23 cases with savings, the cheaper schedule required more deadheading. At an illustrative non-energy cost of USD 0.50/km, 14 of the 34 cases retained a net saving above tolerance.

We believe that the experiments in this paper give an initial understanding of some of the complications associated with this research area. However, our cases overlap and only five buses compete for plugs. The search may miss better assignments, so zero observed savings do not rule out further improvements. A full-fleet study should account for plug use by other buses, driver time and overnight charging.

\begin{credits}
\subsubsection{\ackname}
The authors used Claude for experimental code and figure preparation and OpenAI Codex for literature searches, analysis scripts, figure preparation and drafting. The authors reviewed the content and take responsibility for the paper.
\subsubsection{\discintname}
The authors declare that they have no competing interests relevant to this article.
\end{credits}

\bibliographystyle{splncs04}
\bibliography{references}
\end{document}